\documentclass[11pt]{article}
\usepackage{amsmath,amssymb,amsthm,amscd,eucal}
\usepackage{mathtools}
\usepackage{latexsym}
\usepackage{xparse}
\usepackage{graphicx}
\usepackage[usenames]{color} 
\usepackage{enumerate}
\usepackage{hyperref}
\usepackage{pgf,tikz}
\usetikzlibrary{arrows.meta}
\usepackage{cleveref}
\usepackage[all,pdf]{xy}
\usepackage[affil-it]{authblk}
\usetikzlibrary{positioning}

\numberwithin{equation}{section}

\newtheorem{thm}{Theorem}[section]
\newtheorem{lemma}[thm]{Lemma}
\newtheorem{prop}[thm]{Proposition}
\newtheorem{cor}[thm]{Corollary}

\theoremstyle{definition}

\newtheorem{remark}[thm]{Remark}

\newcommand{\FF}{\mathbb{F}}  
\newcommand{\LL}{\mathbb{L}}

\newcommand{\CC}{\mathbb{C}}  
 
\newcommand{\KK}{\mathbb{K}}

\newcommand{\cZ}{\mathcal{Z}} 
 
\newcommand{\N}{\mathcal{N}} 

\newcommand{\EE}{\mathbb{E}}

\newcommand\fsl{\mathfrak{sl}}

\newcommand\rank{\mathsf{rank}}

\DeclareMathOperator{\kdim}{K.dim}
\DeclareMathOperator{\gfrac}{\mathrm{Frac}}
\DeclareMathOperator{\heit}{\mathrm{ht}}

\DeclareMathOperator{\pois}{\mathsf{P}}

\DeclareMathOperator{\jac}{\mathrm{Jac}}

\DeclareMathOperator{\primdeg}{\mathrm{P-prim.deg}}
\DeclareMathOperator{\ratdeg}{\mathrm{P-rat.deg}}
\DeclareMathOperator{\locdeg}{\mathrm{P-loc.deg}}
\DeclareMathOperator{\poisht}{\mathrm{P-ht}}

\DeclareMathOperator{\trdeg}{\mathrm{tr.deg}}
\DeclareMathOperator{\poispec}{\mathsf{P.Spec}}

\DeclareMathOperator{\poisprim}{\mathsf{P.Prim}}

\newcommand\core{\mathcal{P}}

\newcommand\g{\mathfrak{g}}

\newcommand\qi{\mathfrak{q}}
\newcommand\p{\mathfrak{p}}

\DeclareMathOperator{\spec}{\mathsf{Spec}}

\usepackage[letterpaper,margin=1.48in]{geometry}

\newcounter{marg}[section]

\usepackage[normalem]{ulem}%\sout
\newcommand\rsout{\bgroup\markoverwith{\textcolor{red}{\rule[0.5ex]{2pt}{0.4pt}}}\ULon}

\begin{document} 
	
	\title{A strong Poisson Dixmier--Moeglin equivalence for Jacobian Poisson structures}
   \author{Nirina Albert Razafimandimby\\ up202212304@edu.fc.up.pt}
  \affil{Departamento de Matemática, Faculdade de Ciências, Universidade do Porto, \protect\\ Rua do Campo Alegre s/n, 4169--007 Porto, Portugal}
 \date{\today}
	
	\maketitle
	
	\begin{abstract}
		Let $\KK$ be an uncountable algebraically closed field of characteristic zero, and let $A = \KK[x_1, \ldots, x_n]$ ($n \ge 3$) be a polynomial algebra equipped with the Jacobian bracket determined by $n-2$ rational functions $\frac{f_1}{g_1}, \ldots, \frac{f_{n-2}}{g_{n-2}} \in \KK(x_1, \ldots, x_n)$. Jordan and Oh  \cite{JO14} described the Poisson-prime and Poisson primitive spectra of $A$ and established the classical Poisson Dixmier--Moeglin equivalence for this class of algebras. In this paper, we extend their result by proving that every Jacobian Poisson algebra satisfies the strong Poisson Dixmier--Moeglin equivalence: for every Poisson-prime ideal $P$ of $A$, the Poisson primitivity degree, Poisson local closure degree, and Poisson rationality degree of $P$ coincide. Along the way, we also show that every Poisson primitive ideal of $A$ has Poisson height at least $n-2$.
	\end{abstract}
	\medskip
	\renewcommand{\thefootnote}{} 
	\renewcommand{\thefootnote}{\arabic{footnote}}

\section{Introduction}

Throughout, $\KK$ denotes an uncountable algebraically closed field of characteristic zero. The classical Dixmier--Moeglin equivalence, established by Dixmier \cite{DI77} and Moeglin \cite{MO80} for universal enveloping algebras $U(\g)$ of finite-dimensional Lie algebras $\g$ over $\KK$, characterizes the primitive ideals (annihilators of simple modules) from two different points of view: topologically, as locally closed points in the prime spectrum $\spec U(\g)$, and algebraically, as rational ideals, that is, prime ideals $P$ such that the center of the Goldie quotient ring $\gfrac(U(\g)/P)$ is exactly $\KK$. In
the Poisson setting, Goodearl \cite{GO06} and Oh \cite{OH99}
formulated the corresponding Poisson Dixmier--Moeglin equivalence.
Recall that a Poisson algebra over $\KK$ is a commutative $\KK$-algebra $A$ equipped
with a $\KK$-bilinear Poisson bracket $\{-,-\}$, which is a Lie bracket such that,
for each fixed $a\in A$, the map $\{a,-\}$ is a derivation of $A$.
An ideal $I$ of $A$ is called a Poisson ideal if
$\{A,I\}\subseteq I$, and a Poisson-prime ideal is an ideal
which is both prime and a Poisson ideal. The Poisson-prime
spectrum $\poispec A$ is the set of Poisson-prime ideals of $A$,
with the induced Zariski topology. The Poisson center of $A$ is
$\cZ_{\pois}(A)=\{a\in A\mid \{a,b\}=0\text{ for all }b\in A\}$.
Let $A$ be a noetherian Poisson algebra over $\KK$. For
$P\in\poispec A$, the bracket on $A/P$ extends to
$\gfrac(A/P)$, and one asks whether the following
three conditions are equivalent: $P$ is Poisson primitive, that
is, $P=\core(M)$ is the largest Poisson ideal contained in
some maximal ideal $M$; $P$ is Poisson locally closed, that is,
$\{P\}$ is locally closed in $\poispec A$; and
$P$ is Poisson rational, that is,
$\cZ_{\pois}(\gfrac(A/P))=\KK$.
When they are equivalent for every $P$, $A$ is said to satisfy the
Poisson Dixmier--Moeglin equivalence (PDME).

Several classes of Poisson algebras are known to satisfy the PDME,
although it does not hold in general. For affine
Poisson algebras in characteristic zero, Oh proved that Poisson
locally closed ideals are Poisson primitive and Poisson primitive
ideals are Poisson rational \cite[1.7(i) and 1.10]{OH99}; the content
of the PDME is therefore the reverse implications. Brown and
Gordon \cite[Lemma 3.4]{BG03} proved the PDME for affine Poisson
algebras with only finitely many Poisson primitive ideals, and
Goodearl \cite[Theorem 4.3 and Example 4.9]{GO06} established
it for the coordinate ring $\CC[G]$ of a semisimple
algebraic group with its standard Poisson--Lie structure. Bell,
Launois, Le\'on S\'anchez and Moosa \cite{BLSM15} showed that Poisson
rational and Poisson primitive ideals always coincide, that the
full PDME holds in Krull dimension at most three, and that it fails
in every Krull dimension at least four. Launois and Le\'on
S\'anchez \cite{LS19} proved the PDME for cocommutative affine
Poisson--Hopf algebras. Jordan and Oh \cite{JO14} proved the PDME
for the Jacobian Poisson algebras studied here, where the
Poisson-prime and Poisson primitive spectra are known explicitly.
It is this last class that we revisit, from the quantitative point
of view described next.

The strong form of the equivalence originated on the quantum side.
Bell, Launois and Nolan \cite{BLN17} introduced three degrees of a
prime ideal, measuring how far it is from being primitive, locally
closed and rational, and said that the algebra satisfies the strong
Dixmier--Moeglin equivalence if the three degrees coincide for
every prime ideal. This is already strictly stronger than the
classical equivalence for $U(\fsl_2)$, where the zero
ideal has primitivity and rationality degrees $1$ but local closure
degree $2$ \cite{BLN17}. The Poisson analogue, the \emph{strong Poisson
Dixmier--Moeglin equivalence }(\emph{SPDME}), was introduced in \cite{LLR27}.
For $P\in\poispec A$, let
$\poisht(P)$ denote the Poisson height of $P$, the
supremum of the lengths of chains of Poisson-prime ideals ending at
$P$. Define:
\begin{itemize}
\item The Poisson primitivity degree:
$$\primdeg(P)=
\min\{\poisht(Q/P)\mid Q\supseteq P,\ Q\text{ Poisson
primitive ideal of }A\}.$$
\item The Poisson local closure degree
$\locdeg(P)$, the least nonnegative integer $d$
such that
$\bigcap_{\poisht(Q/P)\ge d+1}Q\ne P$, where the
intersection ranges over Poisson-prime ideals $Q$ of $A$ containing $P$ and an
empty intersection is $A$;
\item The Poisson rationality degree
$$\ratdeg(P)=
\trdeg_{\KK}\cZ_{\pois}(\gfrac(A/P)).$$
\end{itemize}
The algebra $A$ is said to satisfy the SPDME if
$$\primdeg(P)=\locdeg(P)
=\ratdeg(P)
\qquad\text{for every }P\in\poispec A.$$
In particular, the PDME is recovered by specializing to the case
where all three degrees vanish. Every affine Poisson algebra of Krull dimension at most three satisfies
the SPDME \cite{LLR27}.
Moreover, the SPDME is strictly stronger than the PDME \cite{LLR27}:
in every Krull dimension at least four there are algebras satisfying
the PDME but not the SPDME.

In this paper we establish the SPDME for the Jacobian Poisson
algebras of Jordan and Oh. Let $n\ge3$, let
$A=\KK[x_1,\dots,x_n]$, and fix rational functions
$f_1/g_1,\dots,f_{n-2}/g_{n-2}\in\KK(x_1,\dots,x_n)$, where
$f_i,g_i\in A$ are coprime for each $i$. The Jacobian Poisson
bracket on $A$ is defined by
\[
\{f,g\}=(g_1\cdots g_{n-2})^2
\det\jac\!\left(f,g,\frac{f_1}{g_1},\dots,
\frac{f_{n-2}}{g_{n-2}}\right),
\qquad f,g\in A.
\]
Equivalently, if $\N$ is the $(n-2)\times n$ polynomial
matrix whose $i$-th row is $g_i\nabla f_i-f_i\nabla g_i$, then
\begin{equation}\label{jacobian_bracket}
\{x_k,x_\ell\}=(-1)^{k+\ell+1}\det\N^{(k,\ell)}
\qquad (1\le k<\ell\le n),
\end{equation}
where $\N^{(k,\ell)}$ is obtained from
$\N$ by deleting columns $k$ and $\ell$. A Poisson-prime
ideal $P$ of $A$ is residually null if the induced bracket on $A/P$
is zero, and proper otherwise. By \cite[Theorem 1.5]{JO14}, if
$f_1/g_1,\dots,f_{n-2}/g_{n-2}$ are algebraically dependent over
$\KK$, the bracket is identically zero and every prime ideal
is residually null; in the proof we may therefore assume that they
are algebraically independent, so that the bracket is nonzero.

Jordan and Oh \cite[\S\S2--3]{JO14} classified the Poisson-prime and
Poisson primitive spectra of $A$ and proved that $A$ satisfies the
PDME. Our main result computes all three degrees explicitly.

\begin{thm}\label{thm:main}
	Let $A=\KK[x_1,\dots,x_n]$ $(n\ge3)$ carry a Jacobian Poisson bracket. Then $A$ satisfies the SPDME, and for every Poisson-prime ideal $P$ of $A$, its common Poisson degrees are given by
		\begin{align*}
			\primdeg(P)&=\locdeg(P)=\ratdeg(P)\\
			&=
	\begin{cases}
		\kdim(A/P)=n-\heit P, & \text{if $P$ is residually null},\\
		n-\heit P-2, & \text{if $P$ is proper}.
	\end{cases}
		\end{align*}

\end{thm}

The proof divides according to whether $P$ is residually null or proper. In the
residually null case, the quotient $A/P$ carries the zero bracket, and all three
degrees equal $\kdim(A/P)$. Suppose instead that $P$ is proper. Using the
Jordan--Oh stratification, we attach to $P$ a localization $A_\gamma$ of $A$ and
a polynomial subalgebra $C_\gamma\subseteq A_\gamma$ in $n-2$ Poisson central
variables such that
$\poisht P=\heit P
=\heit(PA_\gamma\cap C_\gamma)$.
Localizing $A_\gamma/PA_\gamma$ further at the nonzero elements of
$C_\gamma/(PA_\gamma\cap C_\gamma)$ gives a two-dimensional Poisson algebra over
the fraction field $F$ of $C_\gamma/(PA_\gamma\cap C_\gamma)$; since the induced
bracket on its fraction field is nonzero,
Lemma~\ref{ratdegge} gives
$\ratdeg(P)=\trdeg_{\KK} F=n-\heit P-2$.
For the primitivity and local closure degrees, the key point is
Lemma~\ref{poisheitquojac}, which computes relative
Poisson heights between proper Poisson-prime ideals. The Poisson cores of the maximal ideals
containing $P$ but not $\{A,A\}$ give the upper bounds, and their
intersection equals $P$. The lower bound for the primitivity degree of a
residually null primitive ideal follows from the Eagon--Northcott height
theorem.

The paper is organized as follows. In Section~\ref{sec:spectra} we review the
Jordan--Oh stratification and classification, and prove the uniform
lower bound on the Poisson height of Poisson primitive ideals. In
Section~\ref{spdmejac} we compute the three degrees of an arbitrary
Poisson-prime ideal, completing the proof of Theorem~\ref{thm:main}.

\section{Poisson-prime and Poisson primitive spectra}\label{sec:spectra}
		In this section, we summarize Jordan and Oh's description of the Poisson-prime and Poisson primitive spectra of $A := \KK[x_1, \ldots, x_n]$ \cite[\S\S2--3]{JO14} and establish a uniform lower bound on the Poisson height of Poisson primitive ideals. Jordan and Oh state their results over $\CC$; the arguments used
here remain valid over any algebraically closed field of characteristic
zero. Throughout this section we assume that the Poisson bracket on $A$ is nonzero; equivalently, by \cite[Theorem 1.5]{JO14}, that $f_1/g_1,\dots,f_{n-2}/g_{n-2}$ are algebraically independent over $\KK$. (If the bracket is zero, every prime ideal is residually null and the conclusions of Theorem~\ref{thm:main} are immediate.)
		
		\subsection{Stratification of the Poisson-prime spectrum}
			Jordan and Oh computed the Poisson-prime spectrum $\poispec A$ by partitioning it according to the set \cite[Notation~2.14]{JO14}
			$$\Gamma := \big\{ ((\gamma_1, \delta_1), \ldots, (\gamma_{n-2}, \delta_{n-2})) : \gamma_i, \delta_i \in \{0,1\} \big\},$$
			where each sequence $\gamma$ has length $n-2$. We say that $\gamma$ is \textit{dense} if $(\gamma_i, \delta_i) \neq (0,0)$ for all $i = 1, \ldots, n-2$ \cite[Notation~2.14]{JO14}. For any Poisson-prime ideal $P \in \poispec A$, we define $\gamma(P) := ((\gamma_1, \delta_1), \ldots, (\gamma_{n-2}, \delta_{n-2})) \in \Gamma$ \cite[Notation~2.15]{JO14} by the conditions:
			$$\gamma_i = 0 \iff f_i \in P, \quad \text{and} \quad \delta_i = 0 \iff g_i \in P.$$
			For each $\gamma \in \Gamma$, let $E_\gamma := \{ f_i : \gamma_i = 1 \} \cup \{ g_i : \delta_i = 1 \}$ be a finite subset of $\{ f_1, \ldots, f_{n-2}, g_1, \ldots, g_{n-2} \}$. We define:
			$$\poispec_{\gamma} A := \{ P \in \poispec A : \gamma = \gamma(P) \}.$$
			This yields a partition of the Poisson-prime spectrum \cite[Notation~2.18]{JO14}:
			$$\poispec A = \bigsqcup_{\gamma \in \Gamma} \poispec_\gamma A.$$
		\begin{remark}\label{remdense}
			If $P$ is a Poisson-prime ideal of $A$ with $\gamma(P)$ not dense, then
			$P$ is residually null. Indeed, there is $i$ with $f_i,g_i\in P$, so
			$g_i\nabla f_i-f_i\nabla g_i$ has all entries in $P$. By \eqref{jacobian_bracket}
			every $\{x_k,x_l\}$ lies in $P$. Equivalently: if $P$ is proper, then
			$\gamma(P)$ is dense \cite[Lemma~2.16(1)]{JO14}.
		\end{remark}

		       Fix a dense $\gamma \in \Gamma$ and examine the elements of $\poispec_\gamma A$. Let $A_\gamma$ be the localization of $A$ at the multiplicative set $S_\gamma$ generated by the elements in $E_\gamma$, and consider the subalgebra $C_\gamma := \KK[b_1, \ldots, b_{n-2}] \subseteq \gfrac(A)$ \cite[Notation~2.14]{JO14}, where:
		       $$b_i:= \begin{cases}
		       	\frac{f_i}{g_i} & \text{if $\delta_i= 1$,}\\
		       	\frac{g_i}{f_i} & \text{otherwise.}
		       \end{cases}$$
		       Since $\gamma$ is dense, we have $C_\gamma\subseteq A_\gamma$. Indeed, if
$\delta_i=1$, then $g_i\in E_\gamma$ is a unit in $A_\gamma$, so
$b_i=f_i/g_i\in A_\gamma$. If $\delta_i=0$, then density of $\gamma$ gives
$\gamma_i=1$, so $f_i\in E_\gamma$ is a unit in $A_\gamma$ and
$b_i=g_i/f_i\in A_\gamma$. Thus every generator of $C_\gamma$ lies in
$A_\gamma$, and hence $C_\gamma\subseteq A_\gamma$. Moreover, under the
standing assumption that $f_1/g_1,\dots,f_{n-2}/g_{n-2}$ are algebraically
independent over $\KK$, the elements $b_1,\dots,b_{n-2}$ are also algebraically
independent over $\KK$, since each $b_i$ is either $f_i/g_i$ or its inverse.
Hence $C_\gamma$ is a polynomial algebra in $n-2$ variables.

Finally, if $P\in\poispec_\gamma A$, then
$\gamma(P)=\gamma$, so $E_\gamma\cap P=\varnothing$. Since $P$ is prime, the
multiplicative set $S_\gamma$ generated by $E_\gamma$ is disjoint from $P$.
Therefore $P$ extends to a Poisson-prime ideal
$PA_\gamma\in\poispec A_\gamma$, and
$P=PA_\gamma\cap A$. Moreover, if $P$ is proper, then $PA_\gamma$ is one of the finitely many
minimal prime ideals of $A_\gamma$ over
$(PA_\gamma\cap C_\gamma)A_\gamma$
\cite[Theorem~2.19]{JO14}.
		       \begin{lemma}\label{lem:casimirs-central}
The rational functions $f_1/g_1,\dots,f_{n-2}/g_{n-2}$ lie in the
Poisson center $\cZ_{\pois}(\gfrac(A))$. Consequently
$C_\gamma\subseteq\cZ_{\pois}(A_\gamma)$ for every dense
$\gamma\in\Gamma$.
\end{lemma}

\begin{proof}
The Poisson bracket extends uniquely to $\gfrac(A)$, and the
Jacobian formula remains valid for rational functions, since both sides are
biderivations agreeing on $A\times A$. Let $b\in\gfrac(A)$. For
each $i=1,\dots,n-2$, we therefore have
\[
\left\{b,\frac{f_i}{g_i}\right\}
=
(g_1\cdots g_{n-2})^2
\det\jac\left(
b,\frac{f_i}{g_i},
\frac{f_1}{g_1},\dots,\frac{f_{n-2}}{g_{n-2}}
\right).
\]
The second entry in this list coincides with the $(i+2)$-th entry, so the
determinant is zero. Hence $\{b,f_i/g_i\}=0$ for all
$b\in\gfrac(A)$, and thus
$f_i/g_i\in\cZ_{\pois}(\gfrac(A))$.
Each generator $b_i$ of $C_\gamma$ is $f_i/g_i$ or its inverse $g_i/f_i$;
in the latter case $f_i/g_i$ is nonzero, and the inverse of a nonzero Poisson
central element is Poisson central. Thus every $b_i$ is Poisson central in
$\gfrac(A)$. Since $\gamma$ is dense, we have
$b_i\in A_\gamma$, and therefore
$C_\gamma\subseteq\cZ_{\pois}(A_\gamma)$.
\end{proof}

		       Since $C_\gamma\subseteq\cZ_{\pois}(A_\gamma)$ by Lemma~\ref{lem:casimirs-central}, for
any ideal $I\triangleleft C_\gamma$ its extension $IA_\gamma$ is a Poisson
ideal of $A_\gamma$, and every prime
ideal of $A_\gamma$ minimal over $IA_\gamma$ is Poisson-prime
\cite[Theorem~2.19(1)]{JO14}.

\begin{remark}
For a proper Poisson-prime ideal $P$, the equality
$\poisht P=\heit P$ was observed in
\cite[Remark~2.20]{JO14}. The next lemma is a relative version.
\end{remark}

\begin{lemma}\label{poisheitquojac}
			If $P\subseteq Q$ are proper Poisson-prime ideals of $A$, then
			$$\poisht(Q/P)= \heit Q- \heit P.$$
		\end{lemma}
		
		\begin{proof}
			If $P= Q$ there is nothing to prove. Assume $P\subsetneq Q$ and set
			$m=\heit Q- \heit P >0$. Since $A$ is catenary, every
			chain of Poisson-prime ideals from $P$ to $Q$ has length at most
			$\heit(Q/P)=m$. Thus
			$\poisht(Q/P)\le m$. It remains to construct a chain of
			Poisson-prime ideals from $P$ to $Q$ of length $m$.
			
			Let $\gamma=\gamma(Q)$. Since $Q$ is proper, $\gamma$ is dense by
			Remark \ref{remdense}. The multiplicative set generated by $E_\gamma$ is disjoint from
			$Q$, hence also from $P$. Thus $PA_\gamma$ and $QA_\gamma$ are Poisson-prime ideals of $A_\gamma$, with
			\[
			\heit(PA_\gamma)=\heit P
			\qquad\text{and}\qquad
			\heit(QA_\gamma)=\heit Q,
			\]
			by localization, since $S_\gamma$ is disjoint from $Q$ and hence from every
			prime contained in $Q$.
			Let $\qi=QA_\gamma\cap C_\gamma$. By \cite[Theorem 2.19]{JO14},
			$QA_\gamma$ is minimal over $\qi A_\gamma$. Also, $C_\gamma$ is contained in the Poisson center of $A_\gamma$ by Lemma \ref{lem:casimirs-central}.
			
			We construct Poisson-prime ideals
				$$PA_\gamma=P_0\subsetneq P_1\subsetneq\cdots\subsetneq P_m=QA_\gamma$$
			such that $\heit P_i=\heit P +i$ for all $i$.
			Suppose $P_{i- 1}$ has been constructed, where $1\le i\le m$. Then
			$P_{i-1}\subseteq QA_\gamma$ and
				$$\heit P_{i-1}=\heit P+i- 1< \heit Q
			=\heit(QA_\gamma),$$
			so $P_{i-1}\neq QA_\gamma$. Let $\p_{i-1}=P_{i-1}\cap C_\gamma$. We claim
			that $\p_{i-1}\neq \qi$. Indeed, if $\p_{i-1}=\qi$, then
				$$\qi A_\gamma\subseteq P_{i-1}\subseteq QA_\gamma.$$
			Since $QA_\gamma$ is minimal over $\qi A_\gamma$, this would force
			$P_{i-1}=QA_\gamma$, a contradiction. Hence we may choose
				$$c\in \qi\setminus \p_{i-1}.$$
			Then $c\in QA_\gamma$, $c\notin P_{i-1}$, and $c$ is Poisson central in
			$A_\gamma$. Therefore $P_{i-1}+cA_\gamma$ is a Poisson ideal of $A_\gamma$
			contained in $QA_\gamma$. Choose a minimal prime $P_i$ over
			$P_{i-1}+cA_\gamma$ with $P_i\subseteq QA_\gamma$. By \cite[Lemma~2.2]{BLSM15}, every minimal prime ideal over the Poisson
			ideal $P_{i-1}+cA_\gamma$ is Poisson-prime; hence $P_i$ is Poisson-prime.
			
			Since $c\in P_i\setminus P_{i-1}$, the inclusion
			$P_{i-1}\subsetneq P_i$ is strict. By Krull's Hauptidealsatz \cite[Theorem 13.5]{MA86} applied in
			$A_\gamma/P_{i-1}$, we have $\heit(P_i/P_{i-1})\le 1$. As
			$A_\gamma$ is catenary, it follows that
	      	$$\heit P_i=\heit P_{i-1}+1	= \heit P+ i.$$
			This completes the inductive step. After $m$ steps,
			$P_m\subseteq QA_\gamma$ and
			$\heit P_m=\heit P+ m=\heit Q
			=\heit(QA_\gamma)$, so $P_m=QA_\gamma$.
			
			Finally, contract the chain $P_0\subsetneq\cdots\subsetneq P_m$ to $A$.
			By the localisation correspondence, the contractions
			$Q_i=P_i\cap A$ form a strict chain of prime ideals with $Q_0=P$ and
			$Q_m=Q$. Each $Q_i$ is Poisson, since $P_i$ is Poisson in $A_\gamma$.
			Thus
				$$P=Q_0\subsetneq Q_1\subsetneq\cdots\subsetneq Q_m=Q$$
			is a chain of Poisson-prime ideals of length $m$. Hence
			$\poisht(Q/P)\ge m$, and therefore
			$\poisht(Q/P)=m=\heit Q-\heit P$.
		\end{proof}

Now let $P$ be a proper Poisson-prime ideal of $A$ and put $\gamma=\gamma(P)$;
then $\gamma$ is dense by Remark~\ref{remdense}. If $P\ne\langle0\rangle$, then
$PA_\gamma$ is a nonzero proper Poisson-prime ideal of $A_\gamma$, so by
\cite[Theorem~2.19(2)--(3)]{JO14} it is minimal over $(PA_\gamma\cap C_\gamma)A_\gamma$
and $\heit(PA_\gamma)=\heit(PA_\gamma\cap C_\gamma)$.
Since every prime ideal contained in $P$ is disjoint from $S_\gamma$,
localization gives $\heit P=\heit(PA_\gamma)$. If
$P=\langle0\rangle$, then $PA_\gamma=\langle0\rangle$ and
$PA_\gamma\cap C_\gamma=\langle0\rangle$, so the same equalities hold trivially.
Finally, $\poisht P=\heit P$ will follow from
Lemma~\ref{poisheitquojac} applied to $\langle0\rangle\subseteq P$, noting that
$\langle0\rangle$ is proper since the bracket is nonzero. Thus, for every
proper Poisson-prime ideal $P$ of $A$, with $\gamma=\gamma(P)$, we have
\begin{equation}\label{heit}
\poisht P
=
\heit P
=
\heit(PA_\gamma\cap C_\gamma).
\end{equation}
		       \subsection{Poisson primitive spectrum}\label{poisprimjac}
		       We now describe the Poisson primitive spectrum $\poisprim A$ of $A$. The first step is to identify those maximal ideals that are also Poisson ideals.
		       For each $i = 1, \ldots, n-2$, and for each pair $(\lambda_i, \mu_i) \in \KK^2 \setminus \{(0,0)\}$, define the polynomial
		       $$h_{\lambda_i, \mu_i}:= \lambda_if_i- \mu_ig_i.$$
		       Let $M_p = \langle x_1 - \alpha_1, \ldots, x_n - \alpha_n \rangle$ be a maximal ideal of $A = \mathbb{K}[x_1, \ldots, x_n]$, where $p = (\alpha_1, \ldots, \alpha_n) \in \mathbb{K}^n$. For each $i = 1, \ldots, n-2$, set
		       $$h_i:= h_{g_i(p), f_i(p)}:= g_i(p)f_i- f_i(p)g_i.$$
		       If $f_i(p)=g_i(p)=0$ for some $i$, then $h_i=0$ and the $i$-th row of
$\N(p)$ vanishes, so $M_p$ is a Poisson ideal. Hence, when $M_p$ is not a
Poisson ideal, $(g_i(p),f_i(p))\neq(0,0)$ for every $i$.
		       Note that
		       $$\left(g_i^2\frac{\partial}{\partial x_j}\left(\frac{f_i}{g_i}\right)\right)(p)= g_i(p)\frac{\partial f_i}{\partial x_j}(p)- f_i(p)\frac{\partial g_i}{\partial x_j}(p)= \frac{\partial h_i}{\partial x_j}(p).$$
		       The maximal ideal $M_p$ is a Poisson ideal if and only if for all $1 \leq k, l \leq n$, the following determinant vanishes:
		       $$\{ x_k - \alpha_k, x_l \}(p) = \begin{vmatrix}
		       	e_k \\
		       	e_l \\
		       	\left(g_1^2 \nabla \left(\frac{f_1}{g_1}\right)\right)(p) \\
		       	\vdots \\
		       	\left(g_{n-2}^2 \nabla \left(\frac{f_{n-2}}{g_{n-2}}\right)\right)(p)
		       \end{vmatrix} = 0.$$
		       Equivalently, this holds if and only if the rank of the Jacobian matrix
		       $$\jac(h_1,h_2,\cdots, h_{n-2})(p)= \left(\frac{\partial h_i}{\partial x_j}(p)\right)_{1\leq i\leq n- 2, 1\leq j\leq n}$$
		is strictly less than $n - 2$. Thus, the criterion for a maximal ideal $M_p$ to be Poisson (and consequently Poisson primitive) is that the rank of $\text{Jac}(h_1, \ldots, h_{n-2})$ at $p$ is less than $n - 2$.
		
		To complete the description of all Poisson primitive ideals of $A$, consider now a point $p \in \KK^n$ such that $M_p$ is not a Poisson ideal. Since the Poisson bracket on $A$ is nonzero, such points $p$ form an infinite set. Set $I_p := \langle h_1, \ldots, h_{n-2} \rangle \subsetneq A$. By \cite[Theorem 3.4 and Lemma 3.3(3)]{JO14}, the Poisson core $\core(M_p)$ of $M_p$ is the unique minimal prime ideal over $I_p$ contained in $M_p$. Moreover, $\heit(\core(M_p)) = n - 2$. Since $\core(M_p)$ is a proper Poisson-prime ideal, it follows that
		\begin{equation}\label{poishprimitivnomax}
			\poisht \core(M_p) = \heit \core(M_p) = n - 2.
		\end{equation}
		Summarizing, the Poisson primitive ideals of $A$ consist precisely of:
		\begin{enumerate}
			\item Maximal ideals $M_p$ such that $\rank(\jac(h_1, \ldots, h_{n-2})(p)) < n - 2$.
			\item The minimal prime ideals over the ideals $I_p = \langle h_1, \ldots, h_{n-2} \rangle$ contained in maximal ideals $M_p$ that are not Poisson ideals.
		\end{enumerate}
		While Poisson primitive ideals of the second type always have Poisson height $n - 2$ by~\eqref{poishprimitivnomax}, those of the first type are residually null and may have larger Poisson height; nevertheless, $n - 2$ remains a universal lower bound.
		\begin{prop}\label{poishprimitivmax}
			Let $M_p$ be a maximal ideal of $A$ that is also a Poisson ideal. Then
			
			$$\poisht(M_p) \ge n - 2.$$
			
		\end{prop}
		\begin{proof}
			Let $J=\langle\{A,A\}\rangle$ be the ideal of $A$ generated by all
brackets; it is a Poisson ideal. By the Leibniz rule, $J$ is generated by the coordinate brackets $\{x_k, x_l\}$ for $1 \le k < l \le n$. By \eqref{jacobian_bracket}, $\{x_k, x_l\}$ coincides up to sign with the $(n-2) \times (n-2)$ minor obtained by deleting the $k$-th and $l$-th columns of the $(n-2) \times n$ polynomial matrix

	$$	\N= \begin{pmatrix}
			g_1 \nabla f_1 - f_1 \nabla g_1 \\
			\vdots \\
			g_{n-2} \nabla f_{n-2} - f_{n-2} \nabla g_{n-2}
		\end{pmatrix}.$$
		Thus, $J$ is the determinantal ideal $I_{n-2}(\N)$ of maximal minors of $\N$.
		Since the Poisson bracket on $A$ is non-zero and $M_p$ is residually null, we have $\langle 0 \rangle \subsetneq J \subseteq M_p$. Choose a minimal prime ideal $Q$ of $A$ over $J$ contained in $M_p$. Because $A$ is a domain and $J \neq \langle 0 \rangle$, we have $\heit(Q) \ge 1$. Moreover, applying the Eagon--Northcott height theorem \cite[\S6, Theorem~3]{EN62} to $I_{n-2}(\N)$ gives
		$$\heit(Q) \le \bigl((n - 2) - (n - 2) + 1\bigr)\bigl(n - (n - 2) + 1\bigr) = 3.
		$$
		Since $\KK[x_1, \dots, x_n]$ is catenary and $\heit(M_p) = n$, there exists a saturated chain of prime ideals
		$$
		Q = Q_0 \subsetneq Q_1 \subsetneq \dots \subsetneq Q_{n - \heit(Q)} = M_p.
		$$
		
		Each $Q_j$ contains $J$ and is therefore a residually null Poisson-prime ideal of $A$. Prepending $\langle 0 \rangle \subsetneq Q$ yields a chain of Poisson-prime ideals inside $M_p$ of length $1 + n - \heit(Q)$. Since $\heit(Q) \le 3$, we conclude that
			$$	\poisht(M_p) \ge 1 + n - \heit(Q) \ge n - 2.$$
		\end{proof}
		\begin{cor}\label{poishprimitivall}
			Every Poisson primitive ideal $P$ of $A$ satisfies $\poisht(P) \ge n - 2$. In particular, $\primdeg\langle 0 \rangle= n-2$.
		\end{cor}
		\begin{proof}
			By the classification above, a Poisson primitive ideal is either of the second type, in which case its Poisson height is $n-2$ by~\eqref{poishprimitivnomax}, or a Poisson maximal ideal, in which case Proposition~\ref{poishprimitivmax} gives $\poisht(P)\ge n-2$. This proves the lower bound, and hence $\primdeg\langle0\rangle\ge n-2$. For the reverse inequality, since the bracket is nonzero there exists a point $p\in\KK^n$ such that $M_p$ is not a Poisson ideal. Its Poisson core $\core(M_p)$ is then a Poisson primitive ideal of the second type, so $\poisht(\core(M_p))=n-2$ by~\eqref{poishprimitivnomax}. Thus the minimum defining $\primdeg\langle0\rangle$ is attained at $\core(M_p)$, and $\primdeg\langle0\rangle=n-2$.
		\end{proof}
		\section{The SPDME of the Jacobian Poisson structure}\label{spdmejac}
We are now ready to establish the SPDME for the Jacobian Poisson
algebra $A$. We may assume that $f_1/g_1,\dots,f_{n-2}/g_{n-2}$ are algebraically independent
over $\KK$; otherwise every Poisson-prime ideal is residually null.
Let $P$ be an arbitrary Poisson-prime ideal of $A$. We distinguish
two cases, according to whether $P$ is residually null or proper.

If $P$ is residually null, the quotient $A/P$ carries the zero
Poisson bracket. Then every prime ideal of $A/P$ is Poisson-prime,
the Poisson primitive ideals are the maximal ideals, and
$\poisht=\heit$ on $A/P$. Writing $d=\kdim(A/P)$, every maximal
ideal $M\supseteq P$ satisfies $\heit(M/P)=d$ since $A$ is catenary,
so $\primdeg(P)=d$; the intersection of the Poisson-prime ideals
$Q$ with $\poisht(Q/P)\ge d$ is $P$, while the intersection over
$\poisht(Q/P)\ge d+1$ is empty, hence equal to $A$, so
$\locdeg(P)=d$; and $\cZ_{\pois}(\gfrac(A/P))=\gfrac(A/P)$ has
transcendence degree $d$ over $\KK$, so $\ratdeg(P)=d$. When $P$ is residually null, we obtain
\begin{equation}\label{quantr}
	\primdeg(P) = \locdeg(P) = \ratdeg(P) = \kdim(A/P).
\end{equation}
It remains to compute the three degrees when $P$ is proper.

	\begin{lemma}\label{primlocdegge}
		Let $P$ be a proper Poisson-prime ideal of $A$. Then
		\[
		\primdeg P=\locdeg P=n-2-\heit P.
		\]
	\end{lemma}

	\begin{proof}
		Put $J=\langle\{A,A\}\rangle$ and $m=n-2-\heit P$. By
		\eqref{heit}, $\heit P\leq\kdim C_\gamma=n-2$, so $m\geq 0$,
		and every proper Poisson-prime ideal has height at most $n-2$.

		Let $\mathcal{M}$ be the set of maximal ideals $M$ of $A$ with
		$P\subseteq M$ and $J\not\subseteq M$. Since $J\not\subseteq P$, the
		Nullstellensatz gives $\bigcap_{M\in\mathcal{M}}M=P$. For
		$M\in\mathcal{M}$, $P\subseteq\core(M)$, the ideal $\core(M)$ is proper (otherwise
		$J\subseteq\core(M)\subseteq M$), and $\heit\core(M)=n-2$ by the
		classification in Section~\ref{poisprimjac}. Lemma~\ref{poisheitquojac} gives
		$\poisht(\core(M)/P)=m$. Hence
		$\primdeg P\leq m$.

		Let $Q\supseteq P$ be a Poisson-prime ideal with
		$\poisht(Q/P)\geq m+1$. If $Q$ were proper, then
		Lemma~\ref{poisheitquojac} would give $\heit Q\geq n-1$, which is
		impossible. Thus $Q$ is residually null and contains $P+J$. Therefore
		the intersection of all such $Q$ strictly contains $P$, and
		$\locdeg P\leq m$. If $d<m$, then every $\core(M)$,
		$M\in\mathcal{M}$, satisfies $\poisht(\core(M)/P)\geq d+1$, and
		$\bigcap_{M\in\mathcal{M}}\core(M)\subseteq\bigcap_{M\in\mathcal{M}}M=P$.
		Hence $\locdeg P=m$.

		It remains to show that $\poisht(Q/P)\geq m$ for every
		Poisson primitive ideal $Q\supseteq P$. If $Q$ is proper, then
		$\heit Q=n-2$ and Lemma~\ref{poisheitquojac} gives equality.
		Otherwise $Q=M_p$ is a Poisson maximal ideal. Let $\bar J=(J+P)/P$, a
		nonzero ideal contained in $M_p/P$. It is generated by the maximal minors
		of the image of $\N$ in $A/P$. Choose a minimal prime $\bar Q_1$ over
		$\bar J$ with $\bar Q_1\subseteq M_p/P$. By the Eagon--Northcott theorem
		\cite[\S6, Theorem~3]{EN62},
		$\heit\bar Q_1\leq 3$. Let $Q_1$ be its preimage in $A$. Then
		$P\subsetneq Q_1\subseteq M_p$ and
		$\heit Q_1\leq\heit P+3$. A saturated chain of
		primes from $Q_1$ to $M_p$ has length $n-\heit Q_1$, and each
		of its members contains $J$, so is Poisson-prime. Adding $P$ at the
		bottom gives
		\[
		\poisht(M_p/P)\geq 1+n-\heit Q_1\geq m.
		\]
		Hence $\primdeg P=m$.
	\end{proof}

		\begin{lemma}\label{ratdegge}
			Let $P$ be a proper Poisson-prime ideal of $A$ (in particular, $\heit P \le n-2$, so $P$ is not a Poisson maximal ideal, which is residually null). Then, 
			$$\ratdeg P= n - \heit P - 2.$$
		\end{lemma}
		\begin{proof}
			Put $\gamma=\gamma(P)$. Note that $C_{\gamma} \subseteq A_{\gamma}$, and $PA_{\gamma}$ is a minimal prime ideal over $(PA_{\gamma} \cap C_{\gamma})A_{\gamma}$, with $\heit P = \heit PA_{\gamma} = \heit(PA_{\gamma} \cap C_{\gamma})$. Let $T = (C_{\gamma}/(PA_{\gamma} \cap C_{\gamma})) \setminus\{0\}$, and set $\FF = T^{-1}(C_{\gamma}/(PA_{\gamma} \cap C_{\gamma})) = \gfrac(C_{\gamma}/(PA_{\gamma} \cap C_{\gamma}))$. Then $T^{-1}(A_{\gamma}/PA_{\gamma})$ is a finite type domain over $\FF$. Let $\LL = \gfrac(A_{\gamma}/PA_{\gamma})$. By the properties of affine algebras, we have
			\begin{align}
				\trdeg_{\KK}(\FF) &=\kdim(C_{\gamma}/(PA_{\gamma}\cap C_{\gamma}))= \kdim(C_{\gamma}) - \heit(PA_{\gamma} \cap C_{\gamma})\nonumber\\
				& = n - 2 - \heit(PA_{\gamma} \cap C_{\gamma}), \label{trff} \\
				\trdeg_{\KK}(\LL) &= \kdim(A_{\gamma}) - \heit(PA_{\gamma}) = n - \heit(PA_{\gamma}). \label{trll}
			\end{align}
			By \eqref{trff} and \eqref{trll}, we have $\trdeg_{\KK}(\LL) = \trdeg_{\KK}(\FF) + 2$. Since $\trdeg_{\KK}(\LL) = \trdeg_{\KK}(\FF) + \trdeg_{\FF}(\LL)$, we obtain $\trdeg_{\FF}(\LL) = 2$. Hence $T^{-1}(A_{\gamma}/PA_{\gamma})$ is an $\FF$-algebra of Krull dimension $2$.
			The induced bracket on $\LL$ is nonzero, since $P$ is proper
and localisation at the nonzero elements of the domain $A/P$ is
injective. Moreover $\FF\subseteq\cZ_{\pois}(\LL)$, since
$C_\gamma\subseteq\cZ_{\pois}(A_\gamma)$ by
Lemma~\ref{lem:casimirs-central}. We claim that every $z\in\cZ_{\pois}(\LL)$ is algebraic over $\FF$. Suppose not,
extend $z$ to a transcendence basis $\{z,w\}$ of $\LL$ over $\FF$, and put
$\EE=\FF(z,w)$. Since $z$ and $\FF$ are Poisson central, the bracket vanishes
on $\EE\times \EE$. Note that $\LL$ is a finite separable extension of $\EE$.
Hence, for $x\in E$, the $\FF$-derivation $\{x,-\}$ of $\LL$ vanishes on $\EE$
and therefore on $\LL$. By antisymmetry, for every $y\in\LL$ the derivation
$\{y,-\}$ vanishes on $\EE$, and therefore on $\LL$. Thus the bracket on $\LL$
is zero, a contradiction. Thus $\cZ_{\pois}(\LL)$ is
algebraic over $\FF$, so
$\trdeg_{\KK}\cZ_{\pois}(\LL)=\trdeg_{\KK}\FF$, and we obtain
$\ratdeg P
=\trdeg_{\KK} \cZ_{\pois}(\LL)
=\trdeg_{\KK}\FF
=n-2-\heit P$ by \eqref{trff}.
			\end{proof}
			Combining \eqref{quantr} with Lemmas~\ref{primlocdegge} and \ref{ratdegge} gives the degree formulas of Theorem~\ref{thm:main} in both cases.
		
		\begin{proof}[Proof of Theorem~\ref{thm:main}]
			Let $P \in \poispec A$ be an arbitrary Poisson-prime ideal. We consider two cases depending on whether $P$ is residually null or proper.
			\begin{itemize}
				\item \noindent \textbf{Case 1:} $P$ is residually null. 
			In this case, the quotient $A/P$ carries the zero Poisson bracket, so every prime ideal of \(A/P\) is Poisson-prime and every maximal ideal is Poisson primitive. Consequently, as recorded in \eqref{quantr}, all three invariants coincide with the Krull dimension of $A/P$:
			$$\primdeg(P)=\locdeg(P)=\ratdeg(P)=\kdim(A/P)=n- \heit P.$$
			\item \textbf{Case 2:} $P$ is proper.
			Lemma~\ref{primlocdegge} gives $\primdeg(P) = \locdeg(P) = n - \heit P - 2$, and Lemma~\ref{ratdegge} gives $\ratdeg(P) = n - \heit P - 2$. Thus the three degrees again coincide and equal $n - \heit P - 2$. In particular, for $P=\langle0\rangle$ all three degrees equal $n-2$.
			\medskip
			In all cases, we have $\primdeg(P) = \locdeg(P) = \ratdeg(P)$ for every $P \in \poispec A$, proving that $A$ satisfies the SPDME. Finally, the uniform lower bound $\poisht(P) \ge n - 2$ for every Poisson primitive ideal $P$ of $A$ holds by Corollary \ref{poishprimitivall}.
			\end{itemize}
		\end{proof}
		
		\section*{Acknowledgments}
		
		I thank my PhD supervisors St\'ephane Launois and Samuel Lopes for many helpful discussions and their constant support during the preparation of this paper. 
		
		We acknowledge the support from the bilateral French--Portuguese PESSOA Program (refs.\ PHC PESSOA 2025--54952PC and 2025.08159.CBM). This work was also partially supported by CMUP (under project \href{https://doi.org/10.54499/UID/00144/2025}{UID/00144/2025}) and an FCT scholarship (ref.\ UI/BD/154942/2023).
		
		The author is fully responsible for the mathematical content, logical arguments, and citations. AI tools were used for English language
refinement and for feedback on the mathematical arguments, including
suggested revisions to some proofs, which the author has verified.
		
	\bibliographystyle{abbrv}

				\end{document}